\documentclass[12pt]{amsart}
\usepackage{mathrsfs}
\usepackage{txfonts}
\usepackage{amssymb}
\usepackage{color}
\makeatletter \@mparswitchfalse \makeatother
\newtheorem{theorem}{Theorem}
\newtheorem{lemma}{Lemma}
\newtheorem{corollary}{Corollary}

\def\eqref#1{(\ref{eq#1})}
\def\eqlabel#1{\label{eq#1}}
\begin{document}

\title[]{Automatic maximality of subdiagonal algebras}
\date{}
\author[ ]{Guoxing Ji }
  \address{School  of Mathematics and Statistics,
  Shaanxi Normal University,
  Xian , 710119, People's  Republic of  China}
  \email{gxji@snnu.edu.cn}
 \thanks{This research was supported by the National Natural    Science Foundation of China(No. 12271323)}.

\begin{abstract}
Let $\mathcal M$ be a von Neumann algebra and  $\mathfrak A$   a $\sigma$-weakly closed subdiagonal algebra of
  $\mathcal M$ with respect to a faithful normal conditional expectation $\Phi$. We prove that $\mathfrak A$ is automatically maximal.
\end{abstract}
\renewcommand{\subjclassname}{\textup{2020} Mathematics Subject Classification}


\maketitle
\section{Intruduction}
Arveson introduced subdiagonal algebras in \cite{Arv} as a
noncommutative analogue of classical analytic function algebras. Let    $\mathcal M$ be   a   von Neumann algebra  on a complex Hilbert space $\mathcal H$ and $\mathfrak A\subseteq \mathcal M$ a $\sigma$-weakly closed unital subalgebra of $\mathcal M$.
Assume that  there exists
 a faithful normal conditional expectation $\Phi$  from $\mathcal M$ onto  the diagonal  $\mathfrak D=\mathfrak A\cap \mathfrak A^*$. If $\mathfrak A$ satisfies

(i)   $\Phi$ is  a homomorphism on $\mathfrak A$ and

(ii) $\mathfrak A$ + $\mathfrak A^{*}$ is $\sigma$-weakly dense in $\mathcal M$,\\
then we say that  $\mathfrak A$   is   a subdiagonal algebra   with respect to $\Phi$.

Put $\mathfrak A_0=\mathfrak A\cap\ker\Phi$. Denote by $\mathfrak A_m$
the largest subdiagonal algebra containing $\mathfrak A$ with respect
to $\Phi$(cf. \cite[Theorem~2.2.1]{Arv} and  \cite[Theorem~6.5]{LX}).

Arveson asked whether $\mathfrak A$ is always automatically maximal, that is, $\mathfrak A_m=\mathfrak A$(cf.
\cite[Remark~2.2.3]{Arv}).    In  \cite{Exel}, Exel gave an affirmative answer to this
question in finite case. That is, Exel showed that if $\mathfrak A$ is finite in the sense that
there exists a faithful normal finite trace $\tau$ on $\mathcal M$  such that $\tau\circ \Phi=\tau$, then $\mathfrak A$ is
automatically maximal.  Let $\varphi$ be a faithful normal state of $\mathcal M$ such that $\varphi\circ\Phi=\varphi$.  Ji, Ohwada and Saito \cite[Theorem~2.4]{JOS} proved
that if $\mathfrak A$ is maximal, then $\mathfrak A$ is  invariant under the  modular automorphism group $\varphi$.
Xu \cite[Theorem 1.1]{Xu} proved that  the converse also  holds.   In this paper, we give an affirmative answer to this
question.

\begin{theorem}\label{main} Let $\mathfrak A$ be a  $\sigma$-weakly closed subdiagonal algebra  of $\mathcal M$ with respect to $\Phi$. Then $\mathfrak A$ is automatically maximal.
\end{theorem}

\section{Proof of Theorem 1}

We first suppose that $\mathcal M$ is $\sigma$-finite. Choose a faithful
normal state $\varphi=\varphi\circ\Phi$. Without loss
of generality, we may assume that $\mathcal M$ has   a cyclic
and separating vector $\xi$ in  $\mathcal H$ such that $\varphi(X)=\langle X\xi,\xi\rangle$ for any $X\in\mathcal M$.
  We write $[S]$
for the closed linear span of a subset $S$ in $\mathcal H$  and put
$(\mathfrak A_m)_0=\mathfrak A_m\cap\ker\Phi$.

By   \cite[Lemma 2.1]{JOS},
both algebras give the same orthogonal decomposition
$\mathcal H=\mathcal H_1\oplus\mathcal H_2\oplus\mathcal H_3$, where
\begin{equation}\eqlabel{common}
 \begin{aligned}
 \mathcal H_1&=[\mathfrak A_0\xi]
              =[(\mathfrak A_m)_0\xi],\\
 \mathcal H_2&=[\mathfrak D\xi]
              =[(\mathfrak A_m\cap\mathfrak A_m^*)\xi],\\
 \mathcal H_3&=[\mathfrak A_0^*\xi]
              =[((\mathfrak A_m)_0)^*\xi].
 \end{aligned}
\end{equation}
The middle equality uses the common diagonal. For the general
weight version see \cite[Lemmas~6.4 and 6.6]{LX}.

Let $Q_+$ and $Q_-$ be the orthogonal projections onto $\mathcal H_1$
and $\mathcal H_3$, respectively. For $A\in\mathfrak A$ and
$C\in\mathfrak A_0$ we have
\begin{equation}\eqlabel{split}
 Q_-(A+C^*)\xi=C^*\xi,\qquad Q_+(A+C^*)^*\xi=C\xi.
\end{equation}
By \eqref{common}, every $X\in\mathfrak A_m$ satisfies
\begin{equation}\eqlabel{two}
        Q_-X\xi=0,\qquad Q_+X^*\xi=0 .
\end{equation}
\begin{lemma}\label{off}
Let $P$ be any orthogonal projection on $\mathcal H$ such that
$(I-P)AP=0$ for every $A\in \mathfrak A$. For $V,W\in \mathcal M'$ write
$v=V\xi$ and $w=W\xi$. Then for every $X\in \mathcal M$,
\begin{equation}\eqlabel{matrix}
 \displaystyle
 \langle (I-P)XPv,w\rangle
   =\langle Pv,W Q_+X^*\xi\rangle
      -\langle V Q_-X\xi,Pw\rangle .
\end{equation}
In particular, if $X$ satisfies \eqref{two}, then $(I-P)XP=0$.
\end{lemma}

\begin{proof}
If   $X\in \mathfrak A$, then  both sides of \eqref{matrix} vanish by \eqref{two}.
Let $X=C^*\in \mathfrak A_0^*$. Then
$PC^*(I-P)=((I-P)CP)^*=0$,  $Q_+X^*\xi=Q_+C\xi=C\xi$ and  $Q_-X\xi=Q_-C^*\xi=C^*\xi$. Therefore  $PC^*P=PC^*$ and
\[
 \begin{aligned}
 &\ \ \ \ \langle(I-P)XPv,w\rangle\\
 &=\langle(I-P)C^*Pv,w\rangle\\
   &=\langle C^*Pv,w\rangle-\langle PC^*Pv,w\rangle\\
   &=\langle Pv,Cw\rangle-\langle PC^*v,w\rangle\\
   &=\langle Pv,Cw\rangle-\langle C^*v,Pw\rangle\\
   &=\langle Pv,WC\xi\rangle-\langle VC^*\xi,Pw\rangle \\
   &=\langle Pv,WQ_+X^*\xi\rangle-\langle VQ_-X\xi,Pw\rangle.
 \end{aligned}
\]
This is \eqref{matrix}  holds.

Now fix $V,W\in\mathcal M'$ and put $v=V\xi$ and $w=W\xi$.
Since $Q_+$ and $Q_-$ are selfadjoint, for any $X\in\mathcal M$
we have
\[
\begin{aligned}
 \langle Pv,WQ_+X^*\xi\rangle
   &=\langle W^*Pv,Q_+X^*\xi\rangle\\
   &=\langle Q_+W^*Pv,X^*\xi\rangle\\
   &=\langle XQ_+W^*Pv,\xi\rangle,\\
 \langle VQ_-X\xi,Pw\rangle
   &=\langle Q_-X\xi,V^*Pw\rangle\\
   &=\langle X\xi,Q_-V^*Pw\rangle.
\end{aligned}
\]
Also,
\[
 \langle (I-P)XPv,w\rangle
 =\langle XPv,(I-P)w\rangle.
\]
Thus each term in \eqref{matrix} is of the form
$X\mapsto\langle X\eta,\zeta\rangle$, where
$\eta,\zeta\in\mathcal H$ are independent of $X$.
These are normal linear functionals on $\mathcal M$.

By linearity, \eqref{matrix} holds on
$\mathfrak A+\mathfrak A_0^*$.
Since
\(
 \mathfrak A+\mathfrak A_0^*
 =\mathfrak A+\mathfrak A^*
\)
 is $\sigma$-weakly dense in $\mathcal M$,
it follows from the normality of the above functionals
that \eqref{matrix} holds for every $X\in\mathcal M$.

Finally, if $X$ satisfies \eqref{two}, then
\eqref{matrix} gives
\[
 \langle (I-P)XPV\xi,W\xi\rangle=0
 \qquad(V,W\in\mathcal M').
\]
Since $\xi$ is separating for $\mathcal M$, it is cyclic
for $\mathcal M'$. Thus, for each fixed $V\in\mathcal M'$,
the vector $(I-P)XPV\xi$ is orthogonal to the dense
subspace $\mathcal M'\xi$ of $\mathcal H$, and hence
$(I-P)XPV\xi=0$. Using again the density of
$\mathcal M'\xi$ in $\mathcal H$, we obtain
$(I-P)XP=0$.
\end{proof}

\begin{proof}[Proof of Theorem \ref{main}] We first assume that $\mathcal M$ is a  $\sigma$-finite  von Neumann algebra with a cyclic and separating vector $\xi$ in $\mathcal H$.
 Let $ \operatorname{Lat}\mathfrak A=\{P\in\mathcal B(\mathcal H): (I-P)AP=0, \forall A\in \mathfrak A\}$ denote the invariant subspace lattice of $\mathfrak A$ in $\mathcal H$.
 \eqref{two} and Lemma~\ref{off}
give
\begin{equation}\eqlabel{lattice}
       \operatorname{Lat}\mathfrak A
          =\operatorname{Lat}\mathfrak A_m.
\end{equation}
  Indeed, every closed $\mathfrak A$ invariant
subspace is invariant for $\mathfrak A_m$, and the reverse inclusion
of the two lattices follows from $\mathfrak A\subseteq\mathfrak A_m$.

Fix $X\in\mathfrak A_m$ and let $\psi\in\mathcal M_*$ such that $\psi(A)=0$  for every
$A\in \mathfrak A$. In the standard representation a positive normal
functional is implemented by a vector in the natural cone \cite{Haa}.
By polar decomposition there are $\eta,\zeta\in\mathcal H$ such that
\[
             \psi(y)=\langle y\eta,\zeta\rangle
             \qquad(y\in\mathcal M).
\]
Since $I\in\mathfrak A$, we have $\eta\in[\mathfrak A\eta]$ and $\mathfrak A[\mathfrak A\eta]\subseteq [\mathfrak A\eta]$. Thus the orthogonal  projection $P_{[\mathfrak A\eta]}$ onto $[\mathfrak A\eta]$ is in $ \operatorname{Lat}\mathfrak A$.
 By \eqref{lattice}, $P_{[\mathfrak A\eta]}\in  \operatorname{Lat}\mathfrak A_m$. Thus
This subspace is invariant for $\mathfrak A_m$, so
$X\eta\in[\mathfrak A\eta]$. As $\zeta\perp[\mathfrak A\eta]$,
we obtain $\psi(X)=0$. The $\sigma$-weak closedness of $\mathfrak A$
gives $X\in\mathfrak A$. Hence $\mathfrak A_m=\mathfrak A$.

For general $\mathcal M$, let $E$ be a nonzero $\sigma$-finite
projection in $\mathfrak D$. A faithful normal state on
$E\mathfrak D E$ composed with $\Phi|_{E\mathcal M E}$ is faithful
and normal, so $E\mathcal M E$ is $\sigma$-finite. Both
$E\mathfrak A E$ and $E\mathfrak A_m E$ are $\sigma$-weakly closed
subdiagonal algebras for this same restricted expectation. Indeed,
compression preserves the density condition and the common diagonal
is $E\mathfrak D E$. Also $E\mathfrak A E=\mathfrak A\cap E\mathcal M E$,
and similarly for $\mathfrak A_m$. The case just proved gives
\[
                 E\mathfrak A E=E\mathfrak A_m E .
\]
Choose a maximal orthogonal family of nonzero $\sigma$-finite
projections in $\mathfrak D$. Their sum is $I$, since each nonzero
projection dominates the support of a nonzero normal positive
functional. Their finite sums $E$ increase to $I$. For
$X\in\mathfrak A_m$, $EXE\in\mathfrak A$ and $EXE\to X$
$\sigma$-weakly. Hence $\mathfrak A_m=\mathfrak A$.
\end{proof}

By \cite[Theorem~2.2]{JS} and  \cite[Theorem~8.10]{LX}, we have the following corollary.
\begin{corollary}\eqlabel{ann}
For every $\sigma$-weakly closed subdiagonal algebra,
\[
 \begin{aligned}
 \mathfrak A&=\{X\in\mathcal M:\Phi(CX)=0\ \text{for all }C\in\mathfrak A_0\}\\
 &=\{X\in\mathcal M:\Phi(XC)=0\ \text{for all }C\in\mathfrak A_0\}.
 \end{aligned}
\]
In the $\sigma$-finite case $\Phi$ in either test may be replaced by
any faithful normal state $\varphi=\varphi\circ\Phi$.
\end{corollary}

\begin{corollary}
Let $\nu$ be a faithful normal semifinite weight on $\mathcal M$ such that
$\nu\circ \Phi=\nu$ and $\nu|_{\mathfrak D}$ is semifinite. Then
$\sigma_t^\nu(\mathfrak A)=\mathfrak A$ for every real $t$, where $\sigma^\nu=\{\sigma_t^\nu:t\in\mathbb R\}$ is the automorphism group of $\nu$.
\end{corollary}

\begin{proof}
Apply Theorem~\ref{main} and the necessity direction of
\cite[Theorem~6.12]{LX}. For the $\sigma$-finite case, see \cite[Theorem~2.4]{JOS}.
\end{proof}

\noindent{\bf Acknowledgment}  The development and refinement of the mathematical arguments in this manuscript benefited from discussions with ChatGPT. All AI-assisted contributions have been carefully reviewed and verified by the authors, who take full responsibility for the content of the manuscript.

\end{document}